\RequirePackage{iftex}
\ifXeTeX
  \makeatletter
  \@namedef{ver@breakurl.sty}{2099/12/31}
  \makeatother
\fi

\documentclass[hidelinks,nohypdvips,onefignum,onetabnum]{siamart251216}

\usepackage[T1]{fontenc}
\usepackage{microtype,amssymb,mathtools}
\usepackage{booktabs,tabularx,array,enumitem}
\usepackage{needspace,placeins,graphicx}
\hypersetup{pdftitle={Finite-Time Stabilization of Inertial Optimization Dynamics via Nonlinear Feedback}}

\newsiamremark{assumption}{Assumption}
\newsiamremark{example}{Example}
\newsiamremark{remark}{Remark}
\newcommand{\R}{\mathbb R}
\newcommand{\Sg}{\mathcal S}
\newcommand{\norm}[1]{\lVert#1\rVert}

\numberwithin{equation}{section}
\title{Finite-Time Stabilization of Inertial Optimization Dynamics via Nonlinear Feedback}
\headers{Finite-Time Inertial Optimization}{}
\author{Xinli Shi\thanks{Southeast University, Nanjing 210096, China. xinli\_shi@seu.edu.cn}}
\date{December 1, 2026}
\makeatletter
\subtitle{\@date}
\makeatother
\begin{document}
\maketitle
\begin{abstract}
Extending finite-time double-integrator control to optimization is challenging because the minimizer is unknown and powered gradients may be nonconservative. We develop a Lyapunov framework that addresses these geometric obstacles
for continuous, autonomous inertial dynamics. For powered-gradient
feedback, local finite-time stability holds throughout the exponent
region $0<\alpha<\beta<1$ under explicit gradient expansions, with
remainder requirements depending on the departure from homogeneity
matching. For systems admitting an exact energy, a common energy-power
construction relates finite-time convergence to potential growth and
nonlinear damping. This analysis supports gradient-norm, nonlinear-momentum,
and objective-gap designs, and accommodates degenerate minima under suitable growth conditions.
Global attraction extends the local finite-time convergence result
to arbitrary initial states. Under global growth conditions, a
Lyapunov function built from two powers of the energy also yields
an explicit settling-time bound. 
We quantify the settling-time advantage of the proposed inertial dynamics over the first-order gradient flows in a class of ill-conditioned problems. Numerical examples examine this advantage and its limitations under mixed spectral modes and application-dependent transients.
\end{abstract}

\section{Introduction}\label{sec:introduction}
Continuous-time optimization relates the solution of an optimization
problem to the stability of a dynamical system. For inertial dynamics,
finite-time convergence requires both the optimization error and the
velocity to vanish and remain zero. Achieving this property through
continuous, autonomous feedback is difficult when the optimizer is
unknown and only local objective and state information is available.
The main challenge arises from the interplay between objective geometry
and inertial dynamics: replacing a position
error by a gradient may destroy the potential structure used in
finite-time stabilization.

Existing first-order flows achieve asymptotic or finite-time convergence,
depending on the feedback design and assumptions on the objective. Gradient and subgradient
systems relate objective geometry to asymptotic convergence
\cite{bruck1975,bolte2007}; gradient domination also explains rates of
discrete optimization methods~\cite{karimi2016}. Mirror descent and
numerical-integration viewpoints extend these connections
\cite{mertikopoulos2018,scieur2017}. Nonlinear gradient rescaling can
instead produce finite-time convergence. The Lyapunov criterion of Bhat and
Bernstein~\cite{bhat2000}, finite-time gradient flows of Cort\'es
\cite{cortes2006}, and geometry-dependent constructions of Romero and
Benosman~\cite{romero2020} provide representative approaches. For example,
the rescaled gradient flow (RGF) 
\begin{equation}\label{eq:intro-rescaled}
\dot x=-k\Sg_\eta(\nabla f(x)),\qquad
\Sg_a(z)=\|z\|^{a-1}z,\quad \Sg_a(0)=0,
\end{equation}
has finite-time convergence under suitable gradient domination when
$0<\eta<1$ \cite{romero2020}. 

Inertia introduces an independent state and a damping mechanism.
The heavy-ball (HB) dynamics associated with Polyak's method
\cite{polyak1964,attouch2000,alvarez2000} and the Nesterov
accelerated-gradient ordinary differential equation (NAG-ODE) \cite{su2016} take the respective forms
\begin{equation}\label{eq:intro-inertia}
\ddot x+c\dot x+\nabla f(x)=0,
\qquad
\ddot x+\frac{a}{t}\dot x+\nabla f(x)=0.
\end{equation}
For convex objectives, the latter yields an $O(t^{-2})$ objective-gap
bound when $a\ge3$. Subsequent work studies trajectory convergence and
more general damping laws~\cite{attouch2018,attouchcabot2017}.
Accelerated mirror descent, Bregman Lagrangians, and Lyapunov analyses
provide further design principles~\cite{krichene2015,wibisono2016,wilson2021}.
Hessian-driven damping and related discretizations connect curvature,
oscillation control, and acceleration
\cite{alvarez2002,attouch2016,muehlebach2019,shi2022}.
Closed-loop damping extends this perspective~\cite{attouch2023}.
These results primarily describe asymptotic rates. Dry friction can
produce finite-time stopping~\cite{adly2021}, but a stopping point need
not minimize the objective. Doubly nonlinear systems further distinguish
stopping from convergence to a critical point~\cite{adly2024}.

Finite-time stabilization of double integrators provides a foundation
for designing  finite-time inertial optimization dynamics.
Classical constructions use negative-degree homogeneity
\cite{bhat1998,hong2002,bhat2005}. For scalar feedback
$\ddot\xi=-k_1\Sg_\alpha(\xi)-k_2\Sg_\beta(\dot\xi)$,
the relation $\alpha=\beta/(2-\beta)$ gives homogeneity matching.
The work \cite{zavala2022} uses
energy-power Lyapunov functions to establish finite-time stability
throughout $0<\alpha<\beta<1$. Extending this scalar dynamics to optimization dynamics by replacing $\Sg_\alpha(\xi)$ with $\Sg_\alpha(\nabla f)$ requires additional analysis of the objective geometry and the induced restoring force. In several dimensions,
$\Sg_\alpha(\nabla f)$ need not be a gradient field. Near a flat
minimum its order also changes. Even when an exact energy exists,
dissipation may control only velocity; a strict finite-time estimate
must control the full state and balance different growth orders.

This work addresses these obstacles through three linked contributions:
\begin{enumerate}[label=(\arabic*)]
	\item We establish local finite-time stability of powered-gradient
	(PG) inertia throughout $0<\alpha<\beta<1$ under explicit gradient
	expansions. The analysis controls the nonconservative remainder,
	whose required order depends on the position relative to the
	homogeneity-matching curve. A cancellation construction and a
	constant-metric potential subclass provide complementary sufficient
	conditions for global finite-time convergence.
	
	\item We develop a common energy-power analysis that connects
	potential growth and nonlinear damping to finite-time stability.
	This framework supports gradient-norm potential (GNP), nonlinear-momentum (NM), and objective-gap (GAP) designs, which construct exact energies through
	potential or kinetic-energy shaping under distinct information requirements. We further establish local and global convergence conditions,
	allowing degenerate minima under suitable growth assumptions, and derive explicit settling-time bounds under global growth conditions.
	
	\item We quantify an inertial advantage through a controlled
	quadratic comparison. For a fixed initial objective gap in a slow eigendirection and prescribed damping scalings, PG achieves a smaller condition-number exponent than RGF in the settling time estimation.
	Experiments with mixed spectral modes and application problems
	examine the scope of this advantage.
\end{enumerate}


Table~\ref{tab:oracle} summarizes the feedback structures and online
information required by the proposed and representative existing
inertial methods. PG and NM use gradients alone, GNP additionally uses a
Hessian--vector product (HVP), and GAP requires the optimal objective value.
These information requirements determine how each design constructs
or replaces an exact potential. The finite-time guarantees hold under
the corresponding geometric and parameter conditions.


\section{Problem Formulation and Preliminaries}\label{sec:problem}
We consider $\min_{x\in\mathbb R^n}f(x)$ and an isolated minimizer
$x^\star$. Write $e=x-x^\star$, $g=\nabla f$, $H=\nabla^2f$ when it
exists, and $F=f-f^\star$, with $f^\star=f(x^\star)$. The error $e$ and
gap $F$ may be used in the analysis even when they are unavailable to
the feedback. 
For PG, GNP and GAP, the canonical designs have $\dot x=v$ and an acceleration depending on the allowed oracle quantities and $v$. The NM design has
$\dot x=\mathcal S_\rho(p)$ and a first-order equation for $p$. For all dynamics, the target state is $(x^\star,0)$. 
The design objective is to make $(x^\star,0)$ finite-time stable using
only the information permitted by the chosen model.

Throughout this work, we use Euclidean norm and its matrix norm is induced. A nonnegative
function is proper if its sublevels are compact. The notation
$h\asymp\|e\|^m$ denotes two-sided bounds by positive constants.
For $a>0$, the radial power $\Sg_a$ is defined in
\eqref{eq:intro-rescaled}. For $z\ne0$,
$D\Sg_a(z)=\|z\|^{a-1}I+(a-1)\|z\|^{a-3}zz^\top$.
Fractional-power expressions at zero are always interpreted through
their continuous vector-field extension. The concept and the corresponding criterion of finite-time stability are provided below. 
\begin{definition}[Finite-time stability]\label{def:fts}
Consider $\dot z=b(z)$ with continuous $b$ and $b(z^\star)=0$.
The equilibrium $z^\star$ is locally finite-time stable if it is
Lyapunov stable for all solutions and every maximal solution starting
sufficiently nearby is forward complete and satisfies
$z(t)=z^\star$ for all $t\ge T$, for some finite $T$.
It is globally finite-time stable if this property holds for every
initial state.
\end{definition}
\begin{lemma}[Finite-time Lyapunov criterion {\cite{bhat2000}}]\label{lem:fts}
For a continuous autonomous system $\dot z=b(z)$ with $b(0)=0$,
suppose a $C^1$ positive-definite function satisfies
$\nabla V(z)^\top b(z)\le-cV(z)^\vartheta$ on a neighborhood of zero,
where $c>0$ and $0<\vartheta<1$. Then, the origin is locally finite-time
stable, and the settling time $T$ of every solution starting at time $t_0$
in a sufficiently small invariant sublevel satisfies $T-t_0\le\frac{V(z(t_0))^{1-\vartheta}}{c(1-\vartheta)}$. 
\end{lemma}

\begin{table}[tb]
\centering\footnotesize
\caption{Comparison of the proposed finite-time inertial optimization dynamics with existing methods.}
\label{tab:oracle}
\begin{tabular*}{\textwidth}{@{\extracolsep{\fill}}llccc@{}}\toprule
Method & Feedback equation & $f^\star$ & HVP & FTS\\\midrule
HB~\cite{attouch2000,alvarez2000}
& $\dot v=-k_1g-k_2v$ & No & No & No\\[3pt]
NAG-ODE~\cite{su2016,attouch2018}
& $\dot v=-g-(a/t)v$ & No & No & No\\[3pt]
DIN~\cite{alvarez2002}
& $\dot v=-g-cv-bHv$ & No & Yes & No\\[3pt]
DIN-AVD~\cite{attouch2016}
& $\dot v=-g-(a/t)v-bHv$ & No & Yes & No\\[3pt]
\midrule
PG & $\dot v=-k_1\Sg_\alpha(g)-k_2\Sg_\beta(v)$ & No & No & Yes\\[3pt]
GNP & $\dot v=-k_0g-k_1H\Sg_\alpha(g)-k_2\Sg_\beta(v)$ & No & Yes & Yes\\[3pt]
NM & $\dot p=-k_1g-k_2\Sg_\theta(p)$ & No & No & Yes\\[3pt]
GAP & $\dot v=-k_1F^{\sigma-1}g-k_2\Sg_\beta(v)$ & Yes & No & Yes\\\bottomrule
\end{tabular*}
\par\smallskip\raggedright
All methods use $\dot x=v$ except NM, which uses $\dot x=\Sg_\rho(p)$. Symbols ($g, H, F$) are explained in Section \ref{sec:problem}. The $f^\star$ and HVP columns indicate online information requirements; DIN denotes dynamical inertial Newton dynamics; AVD denotes asymptotically
vanishing damping. 
\end{table}

\section{Finite-Time Stability of Potential Dynamics}
\label{sec:common}

Building on the scalar energy-power construction in~\cite{zavala2022},
we consider vector dynamics with a constant metric and a general potential:
\begin{equation}\label{eq:mechanical}
\dot e=v,\qquad P\dot v=-\nabla U(e)-k_2P\Sg_\beta(v),
\quad P=P^\top\succ0,\quad 0<\beta<1, \quad k_2>0.
\end{equation}
Let $\lambda=\lambda_{\min}(P)$, $\Lambda=\lambda_{\max}(P)$ and
\begin{equation}\label{eq:energy}
E=U(e)+\tfrac12 v^\top Pv,\qquad
\dot E=-k_2\norm{v}^{\beta-1}v^\top Pv\le-k_2\lambda\norm{v}^{1+\beta}.
\end{equation}
At $v=0$ the last expression is interpreted continuously. Dissipation alone
does not prove finite-time arrival because it does not directly control
position. The cross term below supplies that control.

\begin{assumption}[Potential conditions]\label{ass:sector}
The potential $U$ is $C^1$, $U(0)=0$, and, for $\norm e\le R$,
\begin{equation}\label{eq:sector}
c_U\norm e^\gamma\le U(e)\le C_U\norm e^\gamma,
\qquad e^\top\nabla U(e)\ge c_R\norm e^\gamma,
\end{equation}
where $c_U,C_U,c_R,R>0$ and $\gamma>1$.
\end{assumption}
Define
\begin{equation}\label{eq:qcrit}
q_c=\frac1\gamma+\frac12,\quad q_v=\frac{3-\beta}{2},\quad
q_m=\frac{1-\beta+\beta\gamma/(\gamma-1)}2,
\quad q_0=\min\{q_c,q_v,q_m\}.
\end{equation}
\begin{theorem}[Local exact-potential FTS]\label{thm:local}
Under Assumption~\ref{ass:sector}, suppose
$1<\gamma<1+\beta.$ Then $q_0>1$. For every $1<q<q_0$, the strict Lyapunov function
$V=E^q+\varepsilon e^\top Pv$ establishes local finite-time stability of the origin.
\end{theorem}
\begin{proof}
Set $r=\norm e$, $s=\norm v$, $\mu=\beta\gamma/(\gamma-1)$, and
$\ell=2q-1+\beta$. The restrictions on $q$ imply
$\ell<\min\{2,\mu\}$ and $q<q_c$. Define
\begin{align}
C_Z&=\Lambda c_U^{-1/\gamma}(2/\lambda)^{1/2},&
D&=qk_2\lambda(\lambda/2)^{q-1},\label{eq:localconstants}\\
\eta&=\frac{c_R}{2k_2\Lambda},&
C_\eta&=(\gamma-1)\gamma^{-\gamma/(\gamma-1)}\eta^{-1/(\gamma-1)}.
\end{align}
Maximizing $r s^\beta-\eta r^\gamma$ over $r\ge0$ proves
$rs^\beta\le\eta r^\gamma+C_\eta s^\mu$. Choose
\begin{equation}\label{eq:epslocal}
0<\varepsilon\le\min\left\{\frac1{2C_Z},
\frac{D}{4(\Lambda+k_2\Lambda C_\eta)}\right\},\qquad
0<h<\min\{1,\lambda/2,c_UR^\gamma\}.
\end{equation}
On the local set $\mathcal D_h=\{(e,v):r<R,\ E\le h\}$, one has $s\le1$ and
$|e^\top Pv|\le C_ZE^{q_c}\le C_ZE^q$. Thus
\begin{equation}\label{eq:Vcompare}
\tfrac12E^q\le V\le\tfrac32E^q.
\end{equation}
Moreover
\begin{align*}
\dot V&\le-qk_2\lambda E^{q-1}s^{1+\beta}
 +\varepsilon\Lambda s^2-\varepsilon c_Rr^\gamma
 +\varepsilon k_2\Lambda rs^\beta\\
&\le-Ds^\ell-\tfrac12\varepsilon c_Rr^\gamma
 +\varepsilon\Lambda s^2+\varepsilon k_2\Lambda C_\eta s^\mu\\
&\le-\tfrac12Ds^\ell-\tfrac12\varepsilon c_Rr^\gamma
 \le-c_EE\le-c_VV^{1/q},
\end{align*}
where one may take
\begin{equation}\label{eq:cE}
c_E=\min\left\{\frac{\varepsilon c_R}{2C_U},\frac D\Lambda\right\},
\qquad c_V=c_E(2/3)^{1/q}.
\end{equation}
The set $\mathcal D_h$ is invariant: energy cannot increase, and its
boundary $r=R$ cannot be reached because there $E\ge c_UR^\gamma>h$.
By Lemma~\ref{lem:fts}, for initial states there, the finite settling-time satisfies
\begin{equation}\label{eq:localtime}
T\le \frac{q}{c_V(q-1)}V(e_0,v_0)^{(q-1)/q}.
\end{equation}
\end{proof}

We next give the global finite-time stability in the following result. 

\begin{theorem}[Global finite-time stability]\label{thm:twopower}
Suppose \eqref{eq:sector} holds globally with $1<\gamma<1+\beta$. Choose
\begin{equation}\label{eq:qglobal}
1<q_-<\min\{q_c,q_v,q_m\},\qquad q_+>\max\{q_c,q_v,q_m\}.
\end{equation}
Then, for sufficiently small $\varepsilon>0$,
\begin{equation}\label{eq:Vglobal}
V_2=E^{q_-}+E^{q_+}+\varepsilon e^\top Pv
\end{equation}
is globally positive definite and proper, and the global finite-time stability holds.
\end{theorem}
\begin{proof}
Let $D_\pm=q_\pm k_2\lambda(\lambda/2)^{q_\pm-1}$ and
$p_\pm=2q_\pm-1+\beta$. Use $C_Z,C_\eta,\eta$ from
\eqref{eq:localconstants}. Since $q_-<q_c<q_+$,
$E^{q_c}\le E^{q_-}+E^{q_+}$. Choosing
\[
\varepsilon\le\min\left\{\frac1{2C_Z},
\frac{\min(D_-,D_+)}{4(\Lambda+k_2\Lambda C_\eta)}\right\}
\]
gives $\frac12(E^{q_-}+E^{q_+})\le V_2\le\frac32(E^{q_-}+E^{q_+})$.
The inequalities $p_-<\min(2,\mu)$ and $p_+>\max(2,\mu)$ imply
$s^2,s^\mu\le s^{p_-}+s^{p_+}$ for every $s\ge0$. Hence
\[
\dot V_2\le-\frac{\varepsilon c_R}{2}r^\gamma
-\frac{D_-}{2}s^{p_-}-\frac{D_+}{2}s^{p_+}\le-c_EE,
\quad
c_E=\min\left\{\frac{\varepsilon c_R}{2C_U},
\frac{\min(D_-,D_+)}\Lambda\right\}.
\]
Since $q_-<q_+$, the higher-power term dominates when $E\ge1$,
whereas the lower-power term dominates when $0\le E\le1$.
Using $V_2\le \frac32(E^{q_-}+E^{q_+})$, we therefore obtain
\[
V_2\le
\begin{cases}
	3E^{q_+}, & E\ge1,\\
	3E^{q_-}, & 0\le E\le1.
\end{cases}
\]
These bounds allow us to estimate the time spent in each energy
regime separately. Since $E$ is nonincreasing, the set
$\{E\le1\}$ is forward invariant. Integration in these two regions gives
the explicit, conservative bound below
\begin{equation}\label{eq:globaltime}
T\le
\frac{q_+3^{1/q_+}}{c_E(q_+-1)}V_2(e_0,v_0)^{(q_+-1)/q_+}
+\frac{3q_-}{c_E(q_--1)}.
\end{equation}
If $E(e_0,v_0)\le1$, only the inner bound
$q_-3^{1/q_-}V_2(e_0,v_0)^{(q_--1)/q_-}/[c_E(q_--1)]$ is needed.
\end{proof}

The following lemma establishes that global attraction, together with local finite-time stability, yields
global finite-time stability.
\begin{lemma}\label{lem:global-attraction}
Consider a continuous autonomous system with a locally finite-time stable
equilibrium. Suppose it admits a $C^1$, positive-definite proper function
$W$ that is nonincreasing along every solution. If the equilibrium is the
only forward trajectory on which $W$ is constant, then it is globally
finite-time stable.
\end{lemma}
\begin{proof}
Compact invariant sublevels ensure forward completeness and Lyapunov
stability. The invariance principle for continuous systems, allowing
nonunique solutions~\cite[Theorem~2]{Cortes2008}, gives attraction to the
equilibrium. Every solution therefore enters a local finite-time
neighborhood in finite time and remains at the equilibrium after arrival.
\end{proof}

\section{Powered-Gradient Dynamics}\label{sec:powered}
Consider
\begin{equation}\label{eq:powered}
\text{PG}: \quad  \dot x=v,\qquad
\dot v=-k_1\Sg_\alpha(g(x))-k_2\Sg_\beta(v),
\qquad k_1,k_2>0.
\end{equation}
Although $g=\nabla f$, its radial power $\mathcal S_\alpha(g)$ generally has no Euclidean
potential. We first analyze this nonconservative case by comparison
with a frozen linear-gradient system.

\subsection{Local finite-time stability for general exponents}\label{sec:general-powered}
For $0<\alpha<\beta<1$, define
\begin{equation}\label{eq:unified-exponents}
\begin{gathered}
\gamma=1+\alpha,\qquad \alpha_h=\frac{\beta}{2-\beta},\qquad
\nu=\frac{[\beta-(2-\beta)\alpha]_+}{2},\\
q=\min\left\{\frac{3-\beta}{2},\,
1+\frac{\beta-\alpha}{\beta(1+\alpha)}\right\}.
\end{gathered}
\end{equation}
\begin{assumption}[Local gradient expansion]\label{ass:unified-gradient}
The function $f$ is $C^1$ near $x^\star$, and for some
$Q=Q^\top\succ0$,
\begin{equation}\label{eq:unified-expansion}
g(x^\star+e)=Qe+h(e),\qquad h(e)=o(\|e\|^{1+\nu})\quad(e\to0).
\end{equation}
The remainder estimate is uniform over directions.
\end{assumption}

By Assumption \ref{ass:unified-gradient}, a first-order expansion suffices for $\alpha\ge\alpha_h$ as $\nu=0$;
below the matching curve a higher-order remainder is required with $\nu>0$.
For example, a locally Lipschitz Hessian and $H(x^\star)\succ0$
imply the assumption throughout the stated exponent region. Indeed, this gives
$h(e)=O(\|e\|^2)=o(\|e\|^{1+\nu})$, since $\nu<1$ throughout
the stated region.

\begin{lemma}[Powered-gradient remainder]\label{lem:remainder}
Under Assumption~\ref{ass:unified-gradient}, for sufficiently small $e$,
\[
\Delta_\alpha(e):=\Sg_\alpha(g(x^\star+e))-\Sg_\alpha(Qe),\qquad
\|\Delta_\alpha(e)\|\le2^{1-\alpha}\|Qe\|^{\alpha-1}\|h(e)\|.
\]
Consequently, $\Delta_\alpha(e)=o(\|Qe\|^{\alpha+\nu})$.
\end{lemma}
\begin{proof}
For small $e$, $\|h(e)\|\le\|Qe\|/2$. Every point on the segment
from $Qe$ to $Qe+h(e)$ has norm at least $\|Qe\|/2$.
Since $\|D\Sg_\alpha(z)\|=\|z\|^{\alpha-1}$ for $z\ne0$,
integration along this segment gives the bound.
\end{proof}
\begin{lemma}[Exponent identities]\label{lem:unified-exponents}
	Let $u=\alpha+\nu$ and $p=2q-1+\beta$. Then
	\begin{equation}\label{eq:unified-identities}
		1<q\le q_c:=\frac1\gamma+\frac12,\qquad
		1<p\le2,\qquad
		1+\beta-\gamma\beta(q-1)\ge\gamma,
	\end{equation}
	and
	\begin{equation}\label{eq:unified-matchingidentities}
		\gamma(q-1)+\frac{1+\beta}{\beta}u=\gamma,
		\qquad u\ge\frac{\beta\gamma}{2}.
	\end{equation}
\end{lemma}
\begin{proof}
	Write $s_0=[\beta-(2-\beta)\alpha]/2$ without taking its positive part,
	$q_v=(3-\beta)/2$, and
	$q_d=1+(\beta-\alpha)/(\beta\gamma)$. Direct calculation gives
	\[
	q_d-q_v=\frac{(1+\beta)s_0}{\beta\gamma},\qquad
	q_v-q_c=-\frac{s_0}{\gamma},\qquad
	q_d-q_c=\frac{s_0}{\beta\gamma}.
	\]
	Both $q_v$ and $q_d$ exceed one. If $s_0\ge0$, then
	$q=q_v\le q_c$, $\nu=s_0$, and $u=\beta\gamma/2$.
	If $s_0\le0$, then $q=q_d\le q_c$, $\nu=0$, and
	$u=\alpha\ge\beta\gamma/2$. Substituting these terms proves
	\eqref{eq:unified-matchingidentities}. Finally, $q\le q_v$ gives $p\le2$,
	and $q\le q_d$ gives the last inequality in \eqref{eq:unified-identities}.
\end{proof}

\begin{theorem}[Local finite-time stability]\label{thm:unified-main}
Under Assumption~\ref{ass:unified-gradient}, the equilibrium
$(x^\star,0)$ of \eqref{eq:powered} is locally finite-time stable
for every $0<\alpha<\beta<1$ and every fixed $k_1,k_2>0$.
\end{theorem}
\begin{proof}
Set $u=\alpha+\nu$, $\lambda=\lambda_{\min}(Q)$,
$\Lambda=\lambda_{\max}(Q)$, $a=k_1/\gamma$, and
$b_-=\lambda/2$, $b_+=\Lambda/2$. Define
\begin{equation}\label{eq:unified-energy}
E_0=a\|Qe\|^\gamma+\tfrac12v^\top Qv.
\end{equation}
Choose $R_0>0$ so that $\|h(e)\|\le\|Qe\|/2$ on $\|Qe\|\le R_0$,
and set
$\omega(R)=\sup_{0<\|Qe\|\le R}\|\Delta_\alpha(e)\|/\|Qe\|^u$.
Lemma~\ref{lem:remainder} gives $\omega(R)\to0$ as $R\downarrow0$.
Throughout, set $\varrho=\norm{Qe}$, $s=\norm{v}$, and retain the full
energy-weighted damping term
\begin{equation}\label{eq:unified-dissipation}
\mathcal D=E_0^{q-1}s^{1+\beta},\qquad
a\varrho^\gamma+b_-s^2\le E_0\le a\varrho^\gamma+b_+s^2.
\end{equation}

Define the positive constants
\begin{align}\label{eq:constant2}
C_Z=a^{-1/\gamma}b_-^{-1/2}, \ \
A=qk_2\lambda, \ \ 
C_\beta=\frac{\beta^\beta}{(1+\beta)^{1+\beta}}, \ \ 
C_m=C_\beta\left(\frac4A\right)^\beta 
k_2^{1+\beta}a^{-\beta(q-1)}.
\end{align}
Choose
\begin{equation}\label{eq:unified-epsilon}
0<\varepsilon\le\min\left\{
\frac1{2C_Z},\quad
\frac{A b_-^{q-1}}{4\Lambda},\quad
\left(\frac{k_1}{2C_m}\right)^{1/\beta}
\right\}, \qquad V_0=E_0^q+\varepsilon(Qe)^\top v.
\end{equation}
Every upper bound is positive for arbitrary fixed positive gains.
Since $\varrho\le a^{-1/\gamma}E_0^{1/\gamma}$ and
$s\le b_-^{-1/2}E_0^{1/2}$,
$|(Qe)^\top v|\le\varrho s\le C_ZE_0^{q_c}.$ 
On $E_0\le1$, Lemma~\ref{lem:unified-exponents} gives $E_0^{q_c}\le E_0^q$.
Consequently the $C^1$ function $V_0$ satisfies
\begin{equation}\label{eq:unified-comparison}
\frac12E_0^q\le V_0\le\frac32E_0^q\qquad(E_0\le1).
\end{equation}

We first estimate the derivative along the frozen system by 
replacing $g(x^\star+e)$ by $Qe$ in \eqref{eq:powered}. Symmetry of $Q$ gives
\begin{align*}
\dot E_{0,\rm fr}&=-k_2s^{\beta-1}v^\top Qv,\\
\frac{d}{dt}\big[(Qe)^\top v\big]_{\rm fr}
&=v^\top Qv-k_1\varrho^\gamma-k_2s^{\beta-1}(Qe)^\top v.
\end{align*}
Expressions containing $s^{\beta-1}$ are interpreted by continuous
extension at $v=0$. Thus
\begin{equation}\label{eq:unified-frozenraw}
\dot V_{0,\rm fr}\le-A\mathcal D+\varepsilon\Lambda s^2
-\varepsilon k_1\varrho^\gamma+\varepsilon k_2\varrho s^\beta.
\end{equation}
On $s\le1$, \eqref{eq:unified-identities} and \eqref{eq:unified-dissipation} imply
\begin{equation}\label{eq:unified-squareabsorb}
\mathcal D\ge b_-^{q-1}s^{2q-1+\beta}
\ge b_-^{q-1}s^2,
\qquad
\varepsilon\Lambda s^2\le\frac A4\mathcal D.
\end{equation}
For $c,z\ge0$ and $\zeta>0$, maximizing over $z$ gives
\begin{equation}\label{eq:unified-youngexact}
cz^{\beta/(1+\beta)}\le\zeta z
+C_\beta\zeta^{-\beta}c^{1+\beta}.
\end{equation}
Apply this with $z=\mathcal D$, $\zeta=A/4$, and
$c=\varepsilon k_2\varrho E_0^{-\beta(q-1)/(1+\beta)}$. For $\varrho>0$,
\begin{align}
\varepsilon k_2\varrho s^\beta
&\le\frac A4\mathcal D+
C_\beta(4/A)^\beta(\varepsilon k_2)^{1+\beta}
\varrho^{1+\beta}E_0^{-\beta(q-1)}\notag\\
&\le\frac A4\mathcal D+C_m\varepsilon^{1+\beta}
\varrho^{1+\beta-\gamma\beta(q-1)}
\le\frac A4\mathcal D+\frac{\varepsilon k_1}{2}\varrho^\gamma,
\qquad\varrho\le1.
\label{eq:unified-mixedabsorb}
\end{align}
The last line uses \eqref{eq:unified-identities} and \eqref{eq:unified-epsilon}.
When $\varrho=0$, its left-hand side is zero, so the final estimate holds
there as well. Combining \eqref{eq:unified-frozenraw}--\eqref{eq:unified-mixedabsorb} yields
\begin{equation}\label{eq:unified-frozenstrict}
\dot V_{0,\rm fr}\le-\frac A2\mathcal D
-\frac{\varepsilon k_1}{2}\varrho^\gamma
\le-d(\varrho^\gamma+\mathcal D),\qquad
d=\min\left\{\frac A2,\frac{\varepsilon k_1}{2}\right\}>0.
\end{equation}

For the actual system, its difference from the frozen field is
$(0,-k_1\Delta_\alpha(e))$. Differentiating $V_0$ with respect to $v$ gives the
exact additional term
\begin{equation}\label{eq:unified-perturbation}
\dot V_0=\dot V_{0,\rm fr}+\mathcal R,
\qquad
\mathcal R=-k_1\big[qE_0^{q-1}Qv+\varepsilon Qe\big]^\top\Delta_\alpha(e).
\end{equation}
For $\varrho\le R\le\min\{R_0,1\}$, Lemma~\ref{lem:remainder} implies
\begin{equation}\label{eq:unified-Rraw}
|\mathcal R|\le k_1\omega(R)
\left[q\Lambda E_0^{q-1}s\varrho^u+\varepsilon\varrho^{1+u}\right].
\end{equation}

We claim that
\begin{equation}\label{eq:unified-productbound}
E_0^{q-1}s\varrho^u\le C_*(\varrho^\gamma+\mathcal D),\qquad
C_*:=\max\left\{1,\frac{\beta}{1+\beta}(a+b_+)^{q-1}\right\}.
\end{equation}
If $s^2\le\varrho^\gamma$, then $E_0\le(a+b_+)\varrho^\gamma$.
Young's inequality and \eqref{eq:unified-matchingidentities} give
\begin{align*}
E_0^{q-1}s\varrho^u
&\le\frac{\mathcal D}{1+\beta}
+\frac{\beta}{1+\beta}E_0^{q-1}\varrho^{u(1+\beta)/\beta}\\
&\le\frac{\mathcal D}{1+\beta}
+\frac{\beta}{1+\beta}(a+b_+)^{q-1}
\varrho^{\gamma(q-1)+u(1+\beta)/\beta}
\le C_*(\mathcal D+\varrho^\gamma).
\end{align*}
If $s^2\ge\varrho^\gamma$, then $u\ge\beta\gamma/2$ and $\varrho\le1$ give
$\varrho^u\le\varrho^{\beta\gamma/2}\le s^\beta$, proving the claim directly.
These inequalities include the zero cases by continuity. Since
$1+u=\gamma+\nu\ge\gamma$, \eqref{eq:unified-Rraw} now gives
\begin{equation}\label{eq:unified-Rbound}
|\mathcal R|\le K\omega(R)(\varrho^\gamma+\mathcal D),\qquad
K=k_1\big(q\Lambda C_*+\varepsilon\big).
\end{equation}
Choose $R\in(0,\min\{R_0,1\}]$ small enough such that $K\omega(R)\le d/2.$ Such a radius exists without a prescribed rate for $\omega$.
Equations \eqref{eq:unified-frozenstrict} and \eqref{eq:unified-Rbound} imply
$\dot V_0\le-(d/2)(\varrho^\gamma+\mathcal D)$ whenever
$\varrho\le R$, $s\le1$, and $E_0\le1$.
By \eqref{eq:unified-squareabsorb},
$
E_0\le a\varrho^\gamma+b_+s^2
\le M(\varrho^\gamma+\mathcal D),\
M=\max\{a,b_+b_-^{1-q}\}.$ 
Using \eqref{eq:unified-comparison}, we obtain
\begin{equation}\label{eq:unified-c}
\dot V_0\le-\frac{d}{2M}E_0\le-cV_0^{1/q},\qquad
c=\frac{d}{2M}\left(\frac23\right)^{1/q}>0.
\end{equation}

Define
\begin{equation}\label{eq:unified-sublevel}
\begin{gathered}
\overline{E}_0=\min\{1,b_-,aR^\gamma\},\qquad
0<\ell<\tfrac12\overline{E}_0^{q},\\
\qquad
\Omega_\ell=\{(e,v):E_0(e,v)\le\overline{E}_0,\ V_0(e,v)\le\ell\}.
\end{gathered}
\end{equation}
The boundary $E_0=\overline E_0$ cannot meet $\Omega_\ell$,
because \eqref{eq:unified-comparison} gives
$V_0\ge\overline E_0^q/2>\ell$ there. On the remaining nonzero
boundary, $\dot V_0<0$. Thus $\Omega_\ell$ is a compact invariant
neighborhood, ensuring forward completeness for every solution starting there. Then, Lemma~\ref{lem:fts} proves the assertion with $T\le qV_0(e_0,v_0)^{(q-1)/q}/[c(q-1)]$.
\end{proof}


\subsection{Global Convergence and Metric Potentials}
At matched exponents, we introduce a gradient--velocity cross term into the Lyapunov design to establish a global
convergence criterion under an upper curvature bound. When the feedback
admits a constant-metric potential, local growth conditions provide
another criterion that also accommodates flat minima.

\begin{theorem}[Global PG convergence at matched exponents]
\label{thm:global-alternatives}
Let $0<\beta<1$, $r=2-\beta$, $\alpha=\beta/r$, and $k_1,k_2>0$.
Suppose $f\in C^2(\mathbb R^n)$, $x^\star$ is its unique stationary
point, $H(x^\star)\succ0$, and $F=f-f^\star$ is positive definite and
proper. Suppose also that $H(x)\preceq LI$ for all $x$ and some $L>0$.
If
\begin{equation}\label{eq:global-effective-gain}
 k_2\ge k_1^{r/2}(L/r)^{\beta/2},
\end{equation}
then $(x^\star,0)$ is globally finite-time stable for \eqref{eq:powered}.
\end{theorem}
\begin{proof}
The curvature bound gives
$F(x-g(x)/L)\le F(x)-\norm{g(x)}^2/(2L)$. Since $F\ge0$, we have
$\norm g^2\le2LF$. Define
\begin{equation}\label{eq:W}
 W=F+A\norm v^{2r}+B g^\top\Sg_r(v),\qquad
 A=\frac{L}{\beta r^2 k_2^2},\qquad B=\frac{1}{rk_2}.
\end{equation}
As the cross term has magnitude at most
$\sqrt{\beta/2}(F+A\norm v^{2r})$, $W$ is positive definite and proper.
The identity $D\Sg_r(v)\Sg_\beta(v)=rv$ cancels $g^\top v$ in $\dot W$.
When $s=\norm v>0$ and $g\ne0$, set
$z=\norm g/s^r$ and $t=-g^\top v/(\norm g\,s)$. Using $r\alpha=\beta$
and $v^\top H v\le Ls^2$, differentiation gives
\[
 \frac{\dot W}{s^{r+1}}\le
 -\frac{L}{\beta k_2}
 +k_1\bigl(2rAtz^\alpha-B[1+(r-1)t^2]z^{1+\alpha}\bigr).
\]
The term in parentheses is nonpositive for $t\le0$. For $0<t\le1$,
its maximum over $z\ge0$ is proportional to
$t^{1+\alpha}/[1+(r-1)t^2]^\alpha$, which increases strictly with $t$.
The maximum is attained at $t=1$ and $z=z_*:=L/(rk_2)$, giving
\begin{equation}\label{eq:global-general-dissipation}
 \dot W\le-\frac{L}{\beta k_2}
 \left(1-\frac{k_1(L/r)^\alpha}{k_2^{1+\alpha}}\right)
 \norm v^{3-\beta}.
\end{equation}
The bound extends by continuity to $g=0$ and $v=0$. Since
$1+\alpha=2/r$, \eqref{eq:global-effective-gain} makes $W$ nonincreasing.

With strict inequality in \eqref{eq:global-effective-gain}, a trajectory
of constant $W$ must have $v\equiv0$. At the threshold, constancy on an
interval with $v\ne0$ forces equality in both the curvature estimate and
the maximization above. Thus $v^\top H v=L\norm v^2$ and
$g=-z_*\Sg_r(v)$ throughout that interval. As $k_1 z_*^\alpha=k_2$,
\eqref{eq:powered} gives $\dot v=0$, and the relation for $g$ gives
$\dot g=0$. This contradicts $v^\top\dot g=v^\top H v=L\norm v^2>0$.
Hence every constant-$W$ trajectory has $v\equiv0$ and $g\equiv0$,
so it stays at $(x^\star,0)$. Finally, $H(x^\star)\succ0$ gives
$g(x^\star+e)=H(x^\star)e+o(\norm e)$, the local expansion required by
Theorem~\ref{thm:unified-main} at matched exponents.
Lemma~\ref{lem:global-attraction} gives global finite-time stability.
\end{proof}


For PG dynamics admitting a constant-metric potential, the local
analysis can accommodate flat minima by relating the feedback exponents
to the growth of the potential. Suppose $P=P^\top\succ0$ and
$U_P\in C^1$ satisfy
\begin{equation}\label{eq:metric}
\nabla U_P(x)=P\Sg_\alpha(g(x)),\qquad U_P(x^\star)=0.
\end{equation}
The energy $E_P=k_1U_P+\tfrac12v^\top Pv$ then satisfies
$\dot E_P=-k_2\norm v^{\beta-1}v^\top Pv$, with the right-hand
side defined as zero at $v=0$.

\begin{theorem}[Finite-time convergence with metric potentials]
	\label{thm:metric}
Let $f$ be $C^1$ near $x^\star$, with $g(x^\star)=0$, and suppose
\eqref{eq:metric} holds there. Assume that, for $e=x-x^\star$
sufficiently small and some $m\ge2$ and $C_g,c_g>0$,
\begin{equation}\label{eq:metric-gradient-growth}
\norm{g(x)}\le C_g\norm e^{m-1},\qquad
 e^\top Pg(x)\ge c_g\norm e^m.
\end{equation}
If $0<\alpha(m-1)<\beta<1$, then $(x^\star,0)$ is locally
finite-time stable for \eqref{eq:powered} for all $k_1,k_2>0$.
If, in addition, $f\in C^1(\mathbb R^n)$, \eqref{eq:metric}
holds globally with a positive-definite proper potential $U_P$,
and $g(x)=0$ only at $x^\star$, then the equilibrium is globally
finite-time stable. If \eqref{eq:metric-gradient-growth} also holds
globally, Theorem~\ref{thm:twopower} yields a global strict Lyapunov
function and the settling-time bound \eqref{eq:globaltime}.
\end{theorem}

\begin{proof}
Set $r=\norm e$ and $\gamma=1+\alpha(m-1)$. For $e\ne0$,
\eqref{eq:metric-gradient-growth} gives $g(x)\ne0$; since
$\alpha<1$, it follows that
\[
e^\top\nabla U_P=\norm g^{\alpha-1}e^\top Pg\ge A r^\gamma,
\qquad \norm{\nabla U_P}\le B r^{\gamma-1},
\]
where $A=c_gC_g^{\alpha-1}$ and $B=\norm P C_g^\alpha$.
Integration along the segment from $x^\star$ to $x$ yields
\[
\frac{A}{\gamma}r^\gamma\le U_P(x)\le\frac{B}{\gamma}r^\gamma.
\]
Thus $U=k_1U_P$ satisfies Assumption~\ref{ass:sector}, and
$1<\gamma<1+\beta$ gives local finite-time stability by
Theorem~\ref{thm:local}.
Under the global hypotheses, $E_P$ is positive definite and proper.
Constancy of $E_P$ along a trajectory forces $v\equiv0$ by the
dissipation identity. The dynamics then give $g\equiv0$, so the
trajectory stays at $(x^\star,0)$. Lemma~\ref{lem:global-attraction}
gives global finite-time stability.
If \eqref{eq:metric-gradient-growth} holds
globally, the same estimates verify the global potential conditions,
and Theorem~\ref{thm:twopower} applies.
\end{proof}

For $m=2$, the exponent condition reduces to $0<\alpha<\beta<1$.
This case includes nondegenerate minima with
$g(x^\star+e)=Qe+o(\norm e)$, $Q=Q^\top\succ0$, whenever
\eqref{eq:metric} holds. To verify the radial condition, observe that
\[
 \varepsilon^{-\alpha}\nabla U_P(x^\star+\varepsilon e)
 \longrightarrow P\Sg_\alpha(Qe)
 \qquad(\varepsilon\downarrow0)
\]
locally uniformly in $e$. The limit is a gradient field. For an
orthonormal basis $\{u_j\}_{j=1}^n$, its Jacobian at $e=Q^{-1}u_j$ is
$P[I+(\alpha-1)u_ju_j^\top]Q$ and is symmetric. Their sum is
$(n+\alpha-1)PQ$, which implies $PQ=QP$ and hence $PQ\succ0$ since $P, Q\succ0$.
Consequently, locally,
\[
 \norm g\le C_g\norm e,\qquad
 e^\top Pg=e^\top PQe+o(\norm e^2)
 \ge\tfrac12\lambda_{\min}(PQ)\norm e^2.
\]
Thus Assumption~\ref{ass:unified-gradient}, together with the global
potential and uniqueness hypotheses of Theorem~\ref{thm:metric},
also yields global finite-time stability.

For quadratic objectives with $g=Qe$, one may take $P=Q$ and
$U_P=\|Qe\|^{1+\alpha}/(1+\alpha)$; the bounds hold globally. For $n=1$ and $Q=1$, the PG dynamics reduce to the scalar
double integrator with power feedback studied in~\cite{zavala2022}.
For $m>2$, the admissible gradient power decreases with the order of flatness.

\paragraph{Boundary example}
The strict exponent inequality cannot generally be replaced by equality.
Fix $m>2$ and consider $f(x)=|x|^m/m$. Its unique minimizer is
$x^\star=0$, with $f''(0)=0$, and
\[
\Sg_\alpha(f'(x))=\Sg_{\alpha(m-1)}(x),\qquad
U_P(x)=\frac{|x|^{1+\alpha(m-1)}}{1+\alpha(m-1)},\quad P=1.
\]
The gradient bounds \eqref{eq:metric-gradient-growth} hold
globally with $C_g=c_g=1$. Thus, for this fixed objective,
every choice $0<\alpha(m-1)<\beta<1$ yields global finite-time
stability for arbitrary positive gains.

Now fix $0<\beta<1$ and choose $\alpha=\beta/(m-1)$.
The restoring potential $U=k_1U_P$ has order $\gamma=1+\beta$,
which lies exactly on the excluded boundary of
Theorem~\ref{thm:local}. For $x>0$, write $u=-v$. Then
\[
\dot x=-u,\qquad \dot u=k_1x^\beta-k_2u^\beta.
\]
For arbitrary $k_1,k_2>0$, set $C=(2k_1/k_2)^{1/\beta}$ and
choose $\delta>0$ such that $C^2\delta^{1-\beta}<k_1$.
On the boundary $u=Cx$,
\[
\frac{d}{dt}(u-Cx)=-k_1x^\beta+C^2x<0
\qquad (0<x\le\delta),
\]
whereas $\dot u>0$ at $u=0$ and $\dot x\le0$ at $x=\delta$.
Hence a solution starting with $0<x(0)<\delta$ and $v(0)=0$
cannot leave the region $0<x\le\delta$, $0\le u\le Cx$
through these boundaries. Within the region, $\dot x\ge-Cx$,
so Gronwall's inequality gives
\[
x(t)\ge x(0)e^{-Ct}>0
\]
at every finite time. This rules out exit through $x=0$, and
boundedness ensures forward continuation. These trajectories
therefore never reach the minimizer in finite time.
The failure persists for every positive gain pair at the boundary,
whereas reducing $\alpha$ below $\beta/(m-1)$ restores finite-time
stability without changing the objective or the PG feedback structure.

\section{Energy-Based Feedback Designs}\label{sec:designs}
The following designs recover exact dissipation by changing the potential or the momentum--velocity relation.

\subsection{Gradient-norm potentials}\label{sec:gnp}

Consider the following second-order gradient-norm potential (GNP) dynamics:
\begin{equation}\label{eq:hvp}
\text{GNP}: \quad \dot x=v,\qquad
\dot v=-k_0g-k_1H\Sg_\alpha(g)-k_2\Sg_\beta(v)
\end{equation}
with $k_0,k_1,k_2>0$ and $0<\alpha<\beta<1.$
The restoring force requires one Hessian--vector product and no Hessian
inverse. It is the gradient of
\begin{equation}\label{eq:UH}
U_H=k_0F+\frac{k_1}{1+\alpha}\norm g^{1+\alpha},\qquad
\nabla U_H=k_0g+k_1H\Sg_\alpha(g).
\end{equation}
The following assumption permits a degenerate Hessian at the minimizer.
It controls the gradient magnitude and the radial derivative of
$\norm g^2/2$. 

\begin{assumption}[Local gradient-norm geometry]
\label{ass:gnp-growth}
The function $f$ is $C^2$ on a neighborhood of $x^\star$, with
$g(x^\star)=0$. There exist $m\ge2$ and positive constants
$R,C_g,c_H$ such that, for $e=x-x^\star$ and $\norm e\le R$,
\begin{equation}
\norm{g(x)}\le C_g\norm e^{m-1},\qquad
e^\top H(x)g(x)\ge c_H\norm e^{2m-2}.
\label{eq:gnp-gradient-geometry}
\end{equation}
\end{assumption}

\begin{theorem}[Local and global finite-time convergence]\label{thm:hvp}
Suppose Assumption~\ref{ass:gnp-growth} holds. Let $k_0,k_1,k_2>0$
and $0<\alpha<\beta<1$ satisfy
\begin{equation}\label{eq:gnp-exponent-region}
\gamma:=(m-1)(1+\alpha)<1+\beta.
\end{equation}
Then $(x^\star,0)$ is locally finite-time stable for \eqref{eq:hvp}.
Moreover, if $f\in C^2(\R^n)$ is convex and $F$ is proper,
the equilibrium is globally finite-time stable.
\end{theorem}

\begin{proof}
Since $\alpha>0$, the map $z\mapsto\norm z^{1+\alpha}$ is $C^1$,
including at zero. Thus $U_H$ is $C^1$ and its gradient is given by
\eqref{eq:UH}. The GNP dynamics therefore have the exact-potential
form of \eqref{eq:mechanical} with $P=I$ and potential $U_H$.
We first verify the local potential conditions \eqref{eq:sector} before establishing global
attraction under the additional assumptions.

Fix $e\ne0$ with $r=\norm e\le R$. Applying the radial bound in
\eqref{eq:gnp-gradient-geometry} at $x^\star+te$, for $0<t\le1$, gives
\[
\frac{d}{dt}\frac12\norm{g(x^\star+te)}^2
=e^\top H(x^\star+te)g(x^\star+te)
\ge c_Ht^{2m-3}r^{2m-2}.
\]
Integrating from zero to one and using $g(x^\star)=0$ yields
$\norm g^2\ge c_Hr^{2m-2}/(m-1)$. Hence
\begin{equation}\label{eq:hvp-local-gradient-bounds}
c_*r^{m-1}\le\norm g\le C_gr^{m-1},\qquad
c_*:=\sqrt{\frac{c_H}{m-1}}.
\end{equation}
Since $x^\star$ is a minimizer, integration of the gradient along
the same segment also gives
\[
0\le F(x)=\int_0^1 e^\top g(x^\star+te)\,dt
\le\frac{C_g}{m}r^m.
\]
Since $m\ge2$ and $\alpha>0$, condition~\eqref{eq:gnp-exponent-region}
implies $1<\gamma<1+\beta<2\le m$. As $r^m\le R^{m-\gamma}r^\gamma$ for $0\le r\le R$, it holds that 
\begin{equation}\label{eq:hvp-local-potential-bounds}
c_Ur^\gamma\le U_H(x)\le C_Ur^\gamma,
\end{equation}
where one may take
\[
c_U=\frac{k_1}{1+\alpha}c_*^{1+\alpha},\qquad
C_U=\frac{k_0C_g}{m}R^{m-\gamma}
    +\frac{k_1}{1+\alpha}C_g^{1+\alpha}.
\]
Here the gradient term supplies the lower bound, while the objective
term has the higher order $m>\gamma$.

For $e\ne0$, the gradient is nonzero by
\eqref{eq:hvp-local-gradient-bounds}. Since $\alpha-1<0$, the
gradient upper bound gives
$\norm g^{\alpha-1}\ge C_g^{\alpha-1}r^{(m-1)(\alpha-1)}$.
Also, $e^\top g\ge-r\norm g\ge-C_gr^m$. Consequently,
\begin{align*}
e^\top\nabla U_H(x)
=k_0e^\top g+k_1\norm g^{\alpha-1}e^\top Hg
\ge-k_0C_gr^m+A_Hr^\gamma,
\quad A_H:=k_1C_g^{\alpha-1}c_H>0.
\end{align*}
Because $m>\gamma$, choose $0<R_0\le R$ such that
$k_0C_gR_0^{m-\gamma}\le A_H/2$. Then, for $r\le R_0$,
\begin{equation}
e^\top\nabla U_H(x)\ge c_Rr^\gamma,
\qquad c_R:=A_H/2>0.
\label{eq:hvp-local-radial-bound}
\end{equation}
The same bound holds at $e=0$ by continuity. Equations
\eqref{eq:hvp-local-potential-bounds} and
\eqref{eq:hvp-local-radial-bound} verify
Assumption~\ref{ass:sector}. Theorem~\ref{thm:local}, with $P=I$
and $1<\gamma<1+\beta$, proves local finite-time stability.

If $f$ is convex and $F$ is proper, the gradient lower bound makes
$x^\star$ an isolated stationary point. Convexity then implies that it
is the unique minimizer and stationary point. The energy
$E_H=U_H+\|v\|^2/2$ is positive definite and proper. Moreover,
$g^\top\nabla U_H=k_0\|g\|^2+k_1\|g\|^{\alpha-1}g^\top Hg>0$
for $g\ne0$. Hence its only constant-energy trajectory is $(x^\star,0)$,
and Lemma~\ref{lem:global-attraction} proves global finite-time stability.
\end{proof}
For $H(x^\star)\succ0$, the assumption holds with $m=2$ and recovers
$0<\alpha<\beta<1$. Larger $m$ permits a degenerate Hessian, but requires
$(m-1)(1+\alpha)<1+\beta$; degeneracy is therefore constrained by the
growth of the gradient-norm potential.

\begin{remark}[Weaker regularity at the minimizer]\label{rem:gnp-weaker-regularity}
The local conclusion of Theorem~\ref{thm:hvp} does not require the
Hessian itself to extend continuously to $x^\star$. It suffices that
$f\in C^1(B_R(x^\star))\cap
C^2(B_R(x^\star)\setminus\{x^\star\})$, $g(x^\star)=0$, and
\eqref{eq:gnp-gradient-geometry} holds for $0<\norm e\le R$ with
$m>1$, provided that
\[
\lim_{x\to x^\star}H(x)\Sg_\alpha(g(x))=0,\qquad
1<\gamma:=(m-1)(1+\alpha)<1+\beta,
\quad 0<\alpha<\beta<1.
\]
The composite Hessian term is then defined as zero at $x^\star$.
The radial integration in the proof still gives
$\norm g\asymp\norm e^{m-1}$, while the gradient upper bound gives
$0\le F=O(\norm e^m)$. The exponent restrictions imply $\gamma<m$,
so $U_H=O(\norm e^\gamma)$ and $\gamma>1$ yield differentiability
at $x^\star$ with zero gradient. The limit condition makes this
gradient continuous. The same sector estimates and absorption of
the higher-order term therefore establish local finite-time stability.

For example, $f(x)=4|x|^{7/4}/7$ is $C^1$ but not $C^2$ at zero.
For $x\ne0$, its gradient and Hessian satisfy
$g(x)=\Sg_{3/4}(x)$ and $H(x)=3|x|^{-1/4}/4$, so
\eqref{eq:gnp-gradient-geometry} holds with
$m=7/4$, $C_g=1$, and $c_H=3/4$.
With $\alpha=3/5$ and $\beta=3/4$,
\[
H(x)\Sg_{3/5}(g(x))=\tfrac34\Sg_{1/5}(x),
\qquad \gamma=\tfrac65<\tfrac74=1+\beta.
\]
Thus the GNP restoring force extends continuously to zero despite
the unbounded Hessian, and the equilibrium is locally finite-time
stable for arbitrary positive gains.
\end{remark}

\subsection{Nonlinear momentum}\label{sec:momentum}
An exact energy can also be obtained using gradients alone by changing
the momentum--velocity relation:
\begin{equation}\label{eq:momentum}
\text{NM}: \quad \dot x=\Sg_\rho(p),\qquad
\dot p=-k_1g(x)-k_2\Sg_\theta(p),\qquad k_1,k_2>0.
\end{equation}
Here $p$ is momentum, whereas the physical velocity is $\Sg_\rho(p)$.
The nonquadratic kinetic energy gives
\begin{equation}\label{eq:EN}
E_N=k_1F+\frac{\|p\|^{1+\rho}}{1+\rho},\qquad
\dot E_N=-k_2\|p\|^{\rho+\theta}.
\end{equation}
The value $f^\star$ is used only in the analysis.

\begin{assumption}[Objective growth]\label{ass:momentum-growth}
The function $f$ is $C^1$ near $x^\star$, $g(x^\star)=0$, and for
some $m>1$ and positive $c_F,C_F,c_g,R$,
\begin{equation}\label{eq:Ngrowth}
c_F\|e\|^m\le F(x)\le C_F\|e\|^m,\qquad
e^\top g(x)\ge c_gF(x)\qquad(\|e\|\le R).
\end{equation}
\end{assumption}
Define
\begin{equation}\label{eq:Ncritical}
q_c^N=\frac1m+\frac1{1+\rho},\quad
q_v^N=\frac{2+\rho-\theta}{1+\rho},\quad
q_m^N=\frac{1+\theta/(m-1)}{1+\rho}.
\end{equation}
\begin{theorem}[Finite-time stability of NM]\label{thm:Nlocal}\label{thm:Nglobal}\label{thm:Nstrict}
Under Assumption~\ref{ass:momentum-growth}, suppose
\begin{equation}\label{eq:Nregion}
0<\rho(m-1)<\theta<1.
\end{equation}
Then \eqref{eq:momentum} is locally finite-time stable at $(x^\star,0)$.
If $f\in C^1(\mathbb R^n)$, $F$ is proper, and $g=0$ only at
$x^\star$, it is globally finite-time stable.
If $f\in C^1(\mathbb R^n)$ and \eqref{eq:Ngrowth} holds globally, choose
$1<q_-<\min(q_c^N,q_v^N,q_m^N)$ and
$q_+>\max(q_c^N,q_v^N,q_m^N)$. For sufficiently small
$\varepsilon>0$,
\begin{equation}\label{eq:NVglobal}
\mathcal V_N=E_N^{q_-}+E_N^{q_+}+\varepsilon e^\top p
\end{equation}
is globally positive definite and proper, with $\dot{\mathcal V}_N\le-c_NE_N$
for a constructive $c_N>0$, and the finite-time settling time satisfies
\begin{equation}\label{eq:Nglobaltime}
T\le\frac{q_+3^{1/q_+}}{c_N(q_+-1)}
\mathcal V_N(e_0,p_0)^{(q_+-1)/q_+}
+\frac{3q_-}{c_N(q_--1)}.
\end{equation}
\end{theorem}
\begin{proof}
Write $r=\|e\|$, $s=\|p\|$, $\kappa_N=1+\rho$,
$a=k_1c_F$, $A=k_1C_F$, $b=k_1c_gc_F$, and $d=1/\kappa_N$.
Then $ar^m+ds^{\kappa_N}\le E_N\le Ar^m+ds^{\kappa_N}$ and
$|e^\top p|\le C_ZE_N^{q_c^N}$, with
$C_Z=a^{-1/m}d^{-1/\kappa_N}$.
Condition \eqref{eq:Nregion} makes all three critical powers greater
than one. Choose $1<q<\min(q_c^N,q_v^N,q_m^N)$ and define
\[
\mu=\frac{\theta m}{m-1},\qquad
\ell=\kappa_N q-1+\theta,\qquad D=qk_2d^{q-1}.
\]
Young's inequality gives $rs^\theta\le\eta r^m+C_\eta s^\mu$,
where $\eta=b/(2k_2)$ and
$C_\eta=(m-1)m^{-m/(m-1)}\eta^{-1/(m-1)}$.
For
\[
0<\varepsilon\le\min\{(2C_Z)^{-1},D/[4(1+k_2C_\eta)]\},
\qquad V_N=E_N^q+\varepsilon e^\top p,
\]
we have $E_N^q/2\le V_N\le3E_N^q/2$ on $E_N\le1$.
Since $\ell<\min\{\kappa_N,\mu\}$, direct differentiation on
$s\le1$ yields
\begin{align*}
\dot V_N
&\le-Ds^\ell+\varepsilon s^{\kappa_N}
-\varepsilon br^m+\varepsilon k_2rs^\theta\\
&\le-\tfrac D2s^\ell-\tfrac{\varepsilon b}{2}r^m
\le-c_NE_N\le-c_N(2/3)^{1/q}V_N^{1/q},
\end{align*}
where $c_N=\min\{\varepsilon b/(2A),D/(2d)\}$.
For $h<\min\{1,d,aR^m\}$, the sublevel $\{E_N\le h,r<R\}$
is compact and invariant, because $E_N$ is nonincreasing and the
boundary $r=R$ is excluded. Lemma~\ref{lem:fts} proves local
finite-time stability. Under the additional global assumptions,
\eqref{eq:EN} and Lemma~\ref{lem:global-attraction} give global
finite-time stability: constant energy forces $p=0$ and then $g=0$.

For global growth, set $D_\pm=q_\pm k_2d^{q_\pm-1}$ and
$\ell_\pm=\kappa_Nq_\pm-1+\theta$. Choose
\[
0<\varepsilon\le\min\{(2C_Z)^{-1},
\min(D_-,D_+)/[4(1+k_2C_\eta)]\}.
\]
Since $q_-<q_c^N<q_+$, the energy powers bound the cross term globally.
Also $\ell_-<\min(\kappa_N,\mu)$ and
$\ell_+>\max(\kappa_N,\mu)$, implying that
$s^{\kappa_N},s^\mu\le s^{\ell_-}+s^{\ell_+}$ for all $s\ge0$.
The same differentiation yields
\[
\dot{\mathcal V}_N\le-\frac{\varepsilon b}{2}r^m
-\frac{D_-}{2}s^{\ell_-}-\frac{D_+}{2}s^{\ell_+}
\le-c_NE_N,
\quad c_N=\min\left\{\frac{\varepsilon b}{2A},
\frac{\min(D_-,D_+)}{2d}\right\}.
\]
As in Theorem~\ref{thm:twopower},
$\mathcal V_N\le3E_N^{q_+}$ on $E_N\ge1$ and
$\mathcal V_N\le3E_N^{q_-}$ on $E_N\le1$.
Integration gives \eqref{eq:Nglobaltime}.
\end{proof}
For differentiable convex objectives, the radial bound follows from
$e^\top g\ge F$. For exactly homogeneous objectives of degree $m$,
the matching choice $\theta=m\rho/(1+\rho)$ lies within
\eqref{eq:Nregion} when $\rho(m-1)<1$; matching is not required by
the theorem. The use of $m$ is analytical and does not require evaluating
the unknown displacement in the feedback.

\begin{remark}[Geometry covered by the NM condition]\label{rem:momentum-growth}
If $f$ is $\mu$-strongly convex and $L$-smooth, then
$\mu\|e\|^2/2\le F\le L\|e\|^2/2$ and
$e^\top g\ge F+\mu\|e\|^2/2\ge(1+\mu/L)F$.
Thus \eqref{eq:Ngrowth} holds globally with $m=2$, and
\eqref{eq:Nregion} reduces to $0<\rho<\theta<1$.
A positive-definite Hessian at the minimizer gives the same geometry locally.
Every $C^1$ positive-definite positively homogeneous gap of degree $m>1$
also satisfies the assumption: extrema on the unit sphere give the
growth bounds, and Euler's identity gives $e^\top g=mF$.
For example, $F=(e^\top Qe)^{m/2}/m$, $Q\succ0$, includes flat minima
when $m>2$. In contrast, $F(e)=e_1^2+e_2^4$ has incompatible axial
growth orders and does not satisfy the two-sided bound for any single
$m$. Convexity alone therefore does not imply this assumption.
\end{remark}

\subsection{Objective-gap shaping}\label{sec:known}
When $f^\star$ is known, shaping the objective gap supplies a tunable
restoring potential without Hessian information:
\begin{equation}\label{eq:gapPower}
\text{GAP}: \quad \dot x=v,\qquad
\dot v=-k_1F^{\sigma-1}g-k_2\Sg_\beta(v),
\end{equation}
corresponding to the potential function $U_G=\frac{k_1}{\sigma}F^\sigma$. 
The force is defined as zero at $F=0$. Its continuity is part of the
following conclusion, rather than an independent evaluation of
$F^{\sigma-1}$ at zero.

\begin{theorem}[Finite-time stability of GAP]\label{thm:gap}
Let $f$ be $C^1$ near $x^\star$, with $g(x^\star)=0$. Suppose that,
locally, for $m>1$ and positive $c_F,C_F,c_g,C_g$,
\begin{equation}\label{eq:gapgrowth}
c_F\|e\|^m\le F\le C_F\|e\|^m,\qquad
e^\top g\ge c_gF,\qquad \|g\|\le C_g\|e\|^{m-1}.
\end{equation}
For $k_1,k_2>0$, $0<\beta<1$, and
\begin{equation}\label{eq:gapregion}
1<m\sigma<1+\beta,
\end{equation}
the restoring force extends continuously to $x^\star$, and
\eqref{eq:gapPower} is locally finite-time stable at $(x^\star,0)$.
If $f\in C^1(\mathbb R^n)$, $F$ is positive definite and proper,
and $g=0$ only at $x^\star$, the convergence is global.
If $f\in C^1(\mathbb R^n)$ and \eqref{eq:gapgrowth} holds globally, the strict Lyapunov function
and time bound of Theorem~\ref{thm:twopower} apply with $P=I$ and
$\gamma=m\sigma$.
\end{theorem}
\begin{proof}
The potential satisfies Assumption~\ref{ass:sector} with
\[
c_U=\frac{k_1}{\sigma}c_F^\sigma,\qquad
C_U=\frac{k_1}{\sigma}C_F^\sigma,\qquad
c_R=k_1c_gc_F^\sigma,\qquad \gamma=m\sigma,
\]
because $e^\top\nabla U_G=k_1F^{\sigma-1}e^\top g\ge k_1c_gF^\sigma$.
Moreover,
\[
\|k_1F^{\sigma-1}g\|
\le k_1C_g\max\{c_F^{\sigma-1},C_F^{\sigma-1}\}
\|e\|^{m\sigma-1}\longrightarrow0.
\]
Since $U_G=O(\|e\|^{m\sigma})=o(\|e\|)$, it is $C^1$ at the
minimizer with gradient zero. Thus
$E_G=U_G+\|v\|^2/2$ satisfies $\dot E_G=-k_2\|v\|^{1+\beta}$.
Theorems~\ref{thm:local} and~\ref{thm:twopower} give the local and
global-growth conclusions. Under the weaker global assumptions,
$E_G$ is proper and its only constant-energy trajectory is the
equilibrium. Together with the local finite-time
stability established above, Lemma~\ref{lem:global-attraction}
yields global finite-time stability.
\end{proof}
For convex $f$, the growth bounds imply the other two conditions on a
smaller neighborhood: convexity gives $e^\top g\ge F$, and testing it at
$y=x+\|e\|g/\|g\|$ gives
$\|g\|\le2^mC_F\|e\|^{m-1}$. For quadratic growth, choosing
$\sigma=(1+\alpha)/2$ recovers $0<\alpha<\beta<1$.
More generally, $U=\Phi(F)$ can replace the power potential $U_G$ whenever
it is $C^1$ and satisfies Assumption~\ref{ass:sector}; the same analysis
then applies to the force $\Phi'(F)g$.

The three designs impose different requirements. GNP preserves
$\dot x=v$ and uses curvature to produce an exact potential. NM retains
gradient-only feedback by modifying kinematics. GAP preserves standard
kinematics and adjusts the effective order through the known objective
gap. None of these information patterns implies a universal ordering
of transient performance.

\section{The Role of Inertia under Ill-Conditioning}\label{subsec:slow_mode_acceleration} To investigate whether the inertial state improves the settling time under ill-conditioning, consider
\begin{equation}\label{eq:slowmode_f}
F_\kappa(x)=\tfrac12e^\top Q_\kappa e,\qquad Q_\kappa\succ0,
\quad\lambda_{\max}(Q_\kappa)=1,\quad\lambda_{\min}(Q_\kappa)=\kappa^{-1}.
\end{equation}
Let $u_{\min}$ be a unit eigenvector for $\lambda=\kappa^{-1}$ and set
\begin{equation}\label{eq:slowmode_init}
e(0)=\sqrt{2F_0\kappa}\,u_{\min},\qquad
v(0)=0\ \text{or}\ p(0)=0,\qquad F_0>0.
\end{equation}
The initial gap is independent of $\kappa$, i.e., $f_\kappa(x(0))-f^\star=F_0$. RGF uses
$\dot x=-k_0\Sg_\alpha(g)$, and HB uses
$\dot x=v$, $\dot v=-k_Hg-c_H\sqrt\lambda\,v$ with $k_H>0$ and $c_H>0$ independent of $\kappa$.
The other methods are defined in \eqref{eq:powered}, \eqref{eq:hvp},
\eqref{eq:momentum}, and~\eqref{eq:gapPower}.

\begin{proposition}[Slow-mode time scales]\label{prop:cmp_spectral_inertia}
For \eqref{eq:slowmode_f}--\eqref{eq:slowmode_init}, let PG and RGF
use the same exponent $\alpha=\beta/(2-\beta)\in(0,1)$, with PG damping
\begin{equation}\label{eq:slowmode_k2}
k_2=d\,k_1^{(2-\beta)/2}\kappa^{-\beta/2},\qquad d>0.
\end{equation}
For GAP, NM, and GNP, let $k_2=c_G\sqrt\lambda$,
$c_N\sqrt\lambda$, and $c_V\sqrt\lambda$, respectively.
All restoring gains and $d,c_G,c_N,c_V,c_H$ are positive and independent
of $\kappa$. Assume $1<2\sigma<1+\beta$ for GAP,
$0<\rho<1$, $\theta=(1+\rho)/2$ for NM, and
$k_0,k_1>0$, $0<\alpha<\beta<1$ for GNP.

The exact settling times satisfy
\begin{align}
T_{\rm RGF}&=\frac{(2F_0)^{(1-\alpha)/2}}{k_0(1-\alpha)}
\kappa^{(1+\alpha)/2},\label{eq:slowmode_t_rgf}\\
T_{\rm PG}&=\frac{(2F_0)^{(1-\alpha)/4}}{\sqrt{k_1}}
\tau_d\kappa^{(1+\alpha)/4},\label{eq:slowmode_t_pg}\\
T_{\rm GAP}&=\frac{F_0^{(1-\sigma)/2}}{\sqrt{k_1}}
\tau_G\kappa^{1/2},\qquad
T_{\rm NM}=\frac{\sqrt{2F_0}}{(2k_1F_0)^{\rho/(1+\rho)}}
\tau_N\kappa^{1/2},\label{eq:cmp_settling_other}
\end{align}
where $\tau_d,\tau_G,\tau_N$ are positive finite settling times of
normalized systems independent of $\kappa$.
For fixed $0<\delta<1$, define
$T_\delta^M=\inf\{t\ge0:F(x(t))\le\delta F_0\}$.
Then
\begin{equation}\label{eq:cmp_first_hit}
\begin{aligned}
T_\delta^{\rm PG}&=C_{{\rm PG},\delta}\kappa^{(1+\alpha)/4},&
T_\delta^{\rm RGF}&=C_{{\rm RGF},\delta}\kappa^{(1+\alpha)/2},\\
T_\delta^M&=C_{M,\delta}\kappa^{1/2}, \
M\in\{{\rm HB,GAP,NM}\},& T_\delta^{\mathrm{GNP}}&=\Theta(\kappa^{1/2})\quad(\kappa\to\infty).
\end{aligned}
\end{equation}
with positive finite constants independent of $\kappa$.
\end{proposition}
\begin{proof}
The slow eigenspace is invariant under every protocol. Write
$e=z u_{\min}$ and $X=\sqrt{2F_0/\lambda}$.
RGF reduces to $\dot z=-k_0\lambda^\alpha\Sg_\alpha(z)$.
Integrating gives \eqref{eq:slowmode_t_rgf}; its first-hit time is
$T_{\rm RGF}(1-\delta^{(1-\alpha)/2})$.
For PG, set $z=Xy$ and $t=s_P\tau$, where
\[
s_P=(X^{1-\alpha}/(k_1\lambda^\alpha))^{1/2}
=\frac{(2F_0)^{(1-\alpha)/4}}{\sqrt{k_1}}
\kappa^{(1+\alpha)/4}.
\]
The matching identity and \eqref{eq:slowmode_k2} reduce the equation to
\begin{equation}\label{eq:slowmode_normalized}
y''+\Sg_\alpha(y)+d\Sg_\beta(y')=0,\qquad (y(0),y'(0))=(1,0).
\end{equation}
The normalized problem is independent of $\kappa$ and globally
finite-time stable by Theorem~\ref{thm:twopower}. Rescaling its
settling and first-hit times proves the PG formulas.

For HB and GAP, the time scales are
$s_H=(k_H\lambda)^{-1/2}$ and
$s_G=(k_1F_0^{\sigma-1}\lambda)^{-1/2}$, respectively.
Their normalized equations, with initial data $(1,0)$, are
\[
y''+(c_H/\sqrt{k_H})y'+y=0,
\qquad y''+\Sg_{2\sigma-1}(y)+d_G\Sg_\beta(y')=0,
\]
where
\[
d_G=c_G k_1^{-(2-\beta)/2}2^{(\beta-1)/2}
F_0^{[(1-\sigma)(2-\beta)+\beta-1]/2}.
\]
For NM, set $P_0=(2k_1F_0)^{1/(1+\rho)}$, $p=P_0w$,
and $t=s_N\tau$ with $s_N=X/P_0^\rho$. This yields
\[
y'=\Sg_\rho(w),\qquad w'=-y-d_N\Sg_\theta(w),\qquad
d_N=\frac{c_N\sqrt{2F_0}}{P_0^{1+\rho-\theta}}.
\]
These normalized systems are independent of $\lambda$.
Theorems~\ref{thm:gap} and~\ref{thm:Nlocal} give finite-time settling
for GAP and NM; HB converges asymptotically. Since $F/F_0=y^2$,
their positive finite normalized hitting times give
\eqref{eq:cmp_settling_other}--\eqref{eq:cmp_first_hit}.


For GNP, set $z=Xy_\lambda$ and $t=\lambda^{-1/2}\tau$. In the
rescaled time, the slow-mode equation becomes
\[
y_\lambda''+k_0y_\lambda+a_\lambda\Sg_\alpha(y_\lambda)
+d_V\Sg_\beta(y_\lambda')=0,
\qquad (y_\lambda(0),y_\lambda'(0))=(1,0),
\]
where
\[
a_\lambda=k_1(2F_0)^{(\alpha-1)/2}\lambda^{(1+\alpha)/2},
\qquad d_V=c_V(2F_0)^{(\beta-1)/2}.
\]
As $\lambda\to0$, $a_\lambda\to0$ while $d_V$ remains fixed.
Let $y_0$ solve the limiting equation with $a_\lambda=0$ and the
same initial data. The energy of the rescaled system is nonincreasing,
so $|y_\lambda|\le1$. For $w=y_\lambda-y_0$, monotonicity of
$\Sg_\beta$ gives
\[
D:=\tfrac12\bigl(|w'|^2+k_0|w|^2\bigr),\qquad
D'\le a_\lambda |w'|.
\]
Since $D(0)=0$, it follows that $\sqrt{2D(\tau)}\le a_\lambda\tau$.
Thus $y_\lambda$ and $y_\lambda'$ converge uniformly to $y_0$ and
$y_0'$ on every bounded time interval.

The limiting energy $\tfrac12(|y_0'|^2+k_0|y_0|^2)$ has derivative
$-d_V|y_0'|^{1+\beta}$, and the origin is its only constant-energy
trajectory. Hence $y_0(\tau)\to0$. For each $0<\delta<1$, let
$\tau_{V,\delta}$ be the first time at which $y_0=\sqrt{\delta}$.
This time is positive and finite. Moreover, $y_0'(\tau_{V,\delta})<0$:
a zero velocity there would give $y_0''=-k_0\sqrt{\delta}<0$,
contradicting $y_0>\sqrt{\delta}$ before the first hit.
Uniform convergence therefore gives convergence of the first-hit
times. Since $F/F_0=y_\lambda^2$ and $t=\sqrt{\kappa}\,\tau$, we obtain
\[
T_\delta^{\rm GNP}
=\sqrt{\kappa}\bigl(\tau_{V,\delta}+o(1)\bigr)
\qquad (\kappa\to\infty).
\]
\end{proof}
For each fixed $\kappa$, GNP also settles in finite time by
Theorem~\ref{thm:hvp}; the proposition only characterizes its first-hit
scaling as $\kappa$ grows. Under the prescribed scalings, PG has the
smaller exponent, and $T_\delta^M/T_\delta^{\rm PG}
=\Theta(\kappa^{(1-\alpha)/4})$ for $M\in\{{\rm HB,GNP,NM,GAP}\}$.
For this slow-mode initialization with a fixed objective gap, the
first-hit times of all five inertial methods grow more slowly with
$\kappa$ than the first-hit time of RGF.
With the same gradient power as RGF, PG halves the exponent of $\kappa$
for both the first-hit time and the settling time, from $(1+\alpha)/2$
to $(1+\alpha)/4$.

\begin{remark}[Acceleration regularity]\label{rem:acceleration_regularity}
For RGF~\eqref{eq:intro-rescaled}, denote the gradient exponent by
$\eta\in(0,1)$. Suppose $f\in C^2$ and $H(x^\star)\succ0$, so that
$\mu I\preceq H(x)\preceq LI$ locally for some $\mu,L>0$.
Differentiation along a nonstationary trajectory gives
$\ddot x=k_0^2D\Sg_\eta(g)H\Sg_\eta(g)$ and hence
\begin{equation}\label{eq:rgf_acceleration_bounds}
 k_0^2\eta\mu\norm g^{2\eta-1}
 \le \norm{\ddot x}\le k_0^2L\norm g^{2\eta-1}.
\end{equation}
As a trajectory approaches $x^\star$ at a finite settling time,
the acceleration norm therefore diverges for $\eta<1/2$, remains
bounded and bounded away from zero for $\eta=1/2$, and tends to zero
for $\eta>1/2$. Only the last case permits a $C^2$ extension by rest.

For PG~\eqref{eq:powered}, continuity of the acceleration feedback
implies $\ddot x\to0$ whenever $(x,v)\to(x^\star,0)$. The same conclusion holds for
GNP~\eqref{eq:hvp} and GAP~\eqref{eq:gapPower} under their stated
continuity assumptions, but does not automatically extend to
NM~\eqref{eq:momentum}, whose kinematic map has a singular derivative
at zero momentum. This regularity advantage concerns RGF with
$\eta\le1/2$, but RGF with $\eta>1/2$ also has continuous terminal
acceleration. 
\end{remark}

\section{Numerical Illustrations}\label{sec:simulation}
In this section, we consider mixed-mode quadratics to examine the conditioning mechanism, and three
applications to test its scope under different objective geometries.
The comparisons use GF, RGF, HB, NAG-ODE, PG, GNP, NM,
and GAP, covering both first- and second-order methods. Specifically, GF is $\dot x=-g$; RGF is \eqref{eq:intro-rescaled} with
unit gain; HB uses linear damping; NAG-ODE uses
$\dot v=-g-3cv/(1+t)$. The proposed methods are defined above.
All restoring gains are one, including $k_0=k_1=1$ for GNP.
Methods share the same initial position in each trial and start with
zero velocity or momentum. The exponents are
$\alpha=\eta=0.6$, $\beta=0.75$, and $(\rho,\theta)=(0.5,0.75)$;
the GAP exponent is specified for each test. These powers satisfy
the corresponding finite-time conditions for positive-definite
quadratic objectives. For the simulation results, reported times are ODE times.

\subsection{Mixed-mode ill-conditioned least squares}\label{sec:illconditioned-experiment}
Let $F_\kappa(x)=\|A_\kappa x\|^2/2$, where
$A_\kappa=\operatorname{diag}(\sqrt{\lambda_1},\ldots,\sqrt{\lambda_{100}})$,
$\lambda_i=\kappa^{-1+(i-1)/99}$, and
$\kappa\in\{10,10^2,10^3,10^4\}$. The first 20 eigenvectors define
the slow subspace. For $\omega\in\{0.1,0.3,0.5,0.7,0.9,1\}$,
we normalize independent Gaussian vectors to obtain unit vectors
$a\in\mathbb R^{20}$ and $b_0\in\mathbb R^{80}$, and set
\begin{equation}\label{eq:ill-experiment-init}
u=(\sqrt\omega\,a^\top,\sqrt{1-\omega}\,b_0^\top)^\top,
\qquad x_i(0)=\sqrt{2/\lambda_i}\,u_i.
\end{equation}
Then $F_0=1$ and the slow modes contribute exactly the fraction
$\omega$ of the initial gap. This is an energy share, with each
squared error weighted by its eigenvalue. Even at $\omega=1$, several
slow modes can be active, extending the test beyond the scalar
initialization in Proposition~\ref{prop:cmp_spectral_inertia}.
We use 30 paired tests per setting, with seeds $7000$--$7029$ and
the same Gaussian draws across conditions and methods.

For GAP, we use $\sigma=0.75$. Damping follows the spectral families
\begin{equation}\label{eq:ill-experiment-damping}
k_2^{\rm PG}=c\kappa^{-\beta/2},\qquad
k_2^{\rm HB,GNP,NM,GAP}=c\kappa^{-1/2},\qquad
a_{\rm NAG}(t)=3c/(1+t).
\end{equation}
For each $(\kappa,\omega)$ and damped method, the same grid
$c\in\{0.25,0.5,1,2,4,8\}$ is evaluated on validation seeds
$6000$--$6002$. Selection first minimizes the number of uncertified
runs, then the median permanent-entry time at $F/F_0=10^{-4}$;
remaining ties favor smaller $c$. The coefficient is then fixed for
all test runs. At $\kappa=10^4$, the selected PG multipliers are
$(2,1,1,1,1,2)$ in increasing order of $\omega$; GNP uses $c=1$,
and the other damped methods use $c=2$.

To account for threshold recrossings, we estimate
\begin{equation}\label{eq:ill-experiment-times}
T_\epsilon^{\rm stay}=\inf\{t:F(x(s))\le\epsilon F_0
\text{ for every }s\ge t\},\qquad
\epsilon\in\{10^{-2},10^{-4},10^{-6}\}.
\end{equation}
Integration continues until a nonincreasing energy certifies
$F\le10^{-6}F_0$ thereafter. The last detected crossing at each
level then estimates $T_\epsilon^{\rm stay}$. The nonincreasing energy functions are stated as follows. 
For PG, with $Q_\kappa=A_\kappa^\top A_\kappa$,
\begin{equation}\label{eq:ill-experiment-certificate}
E_Q=\frac{\|Q_\kappa x\|^{1+\alpha}}{1+\alpha}
+\tfrac12v^\top Q_\kappa v,
\qquad F\le\frac\kappa2\big((1+\alpha)E_Q\big)^{2/(1+\alpha)}.
\end{equation}
For GAP, $F\le(\sigma E_G)^{1/\sigma}$; for HB, NAG-ODE, GNP,
and NM, $F\le E$ using their mechanical or exact energies. 
GF and RGF have nonincreasing objective values. The inertial flows
use adaptive Dormand--Prince $5(4)$ integration with relative and
absolute tolerances $2\times10^{-8}$ and $10^{-11}$. 

\begin{table}[tb]
\centering\small
\caption{Median permanent-entry times $T_{10^{-4}}^{\rm stay}$ over
		$30$ paired test runs, with $\kappa=10^4$.}
\label{tab:ill-conditioned-times}
\begin{tabular}{@{}lrrrrrr@{}}\toprule
Method & $\omega=0.1$ & $0.3$ & $0.5$ & $0.7$ & $0.9$ & $1$\\\midrule
GF & 24100 & 28900 & 31100 & 32500 & 33600 & 34100\\
RGF & 1580 & 2080 & 2350 & 2550 & 2710 & 2770\\
HB & 445 & 467 & 487 & 500 & 512 & 518\\
NAG-ODE & 504 & 688 & 739 & 759 & 774 & 781\\
PG & 205 & 230 & 226 & 220 & 211 & 204\\
GNP & 552 & 576 & 600 & 619 & 636 & 645\\
NM & 262 & 269 & 276 & 281 & 287 & 290\\
GAP & 269 & 279 & 291 & 301 & 312 & 317\\\bottomrule
\end{tabular}
\end{table}
\begin{figure}[tb]
\centering\includegraphics[width=\textwidth]{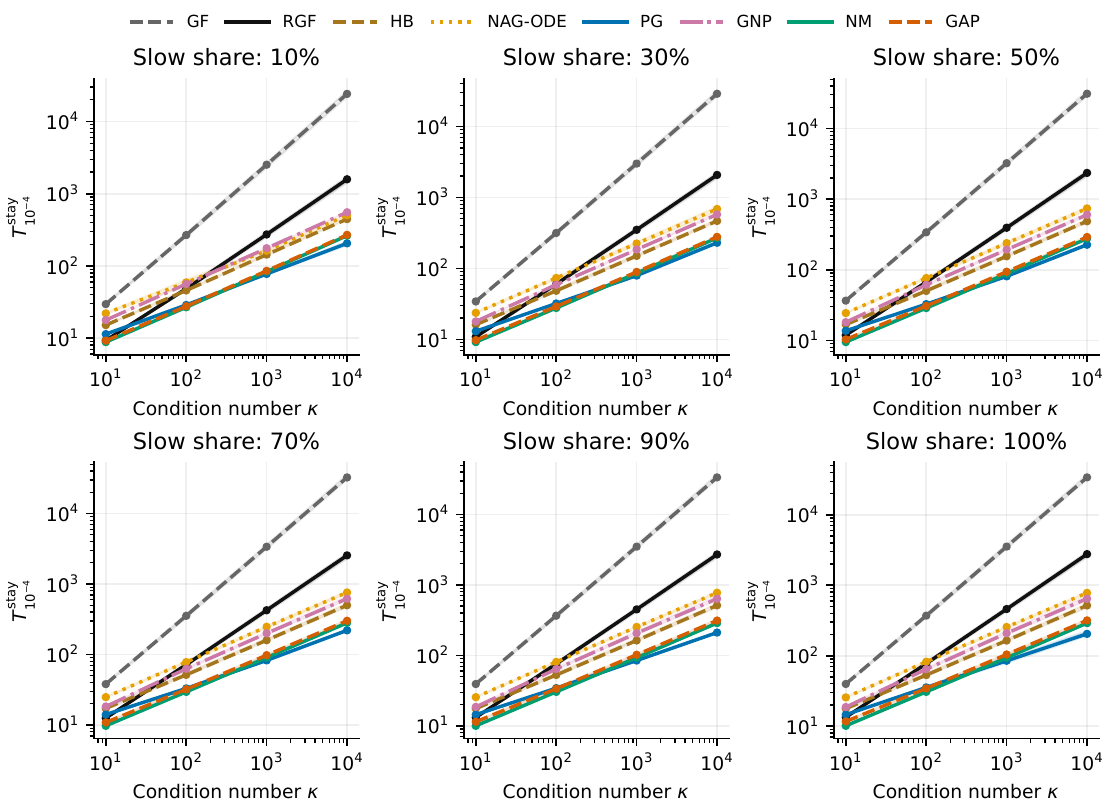}
\caption{Median permanent-entry time versus condition number
	at $F/F_0=10^{-4}$ for different slow-mode shares,
	based on $30$ paired tests.}
\label{fig:ill-conditioned-rates}
\end{figure}
\paragraph{Results and interpretation}
Figure~\ref{fig:ill-conditioned-rates} shows that the advantage of
inertia increases with ill-conditioning. RGF is faster than PG in
every paired test at $\kappa=10$, whereas PG is faster in all tests
at $\kappa\in\{10^2,10^3,10^4\}$. Since PG and RGF share the
gradient power and restoring gain, this comparison isolates the
effect of inertia together with the prescribed damping design.
The mixed-mode results are consistent with the slow-mode scaling comparison in Proposition~\ref{prop:cmp_spectral_inertia}.

\begin{figure}[tb]
\centering\includegraphics[width=\textwidth]{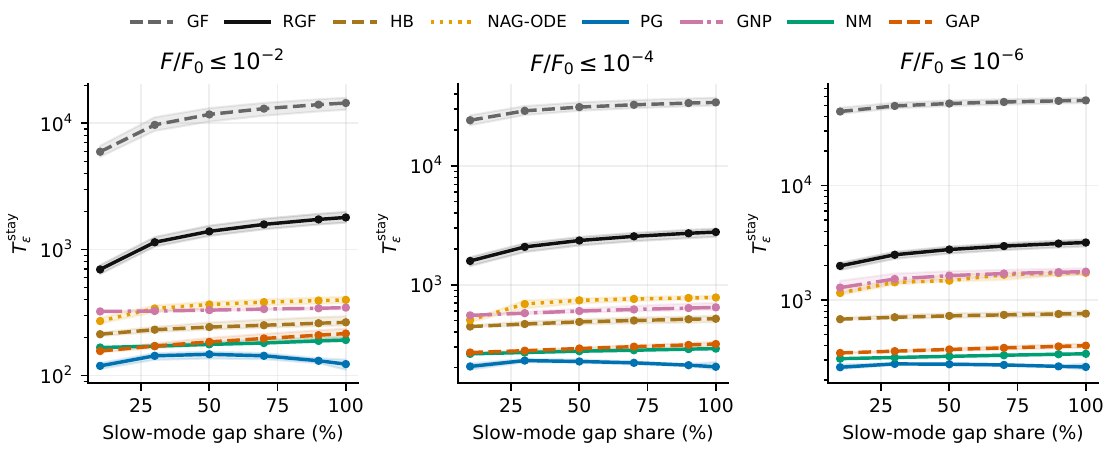}
\caption{Median permanent-entry time versus slow-mode share
	at three accuracy levels for $\kappa=10^4$,
	based on $30$ paired tests.}
\label{fig:ill-conditioned-accuracy}
\end{figure}

\begin{figure}[tb]
\centering\includegraphics[width=\textwidth]{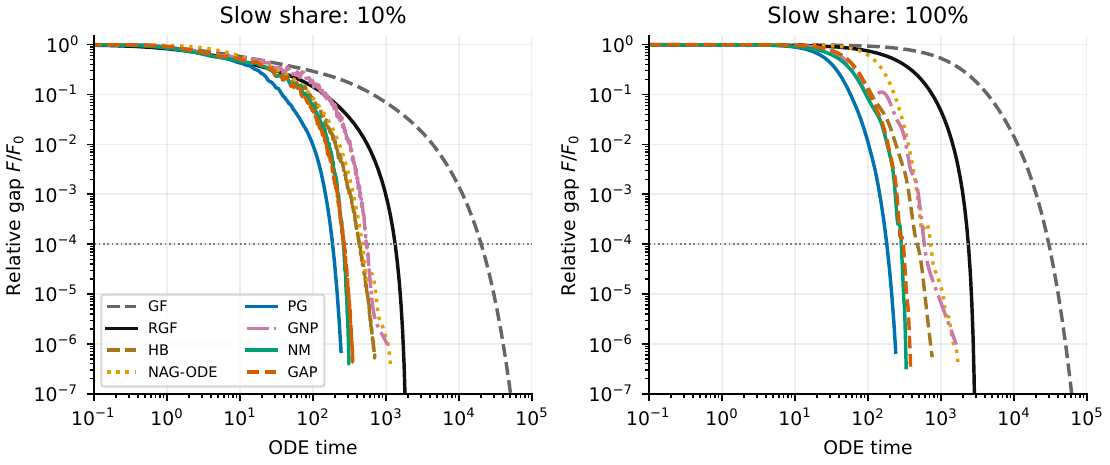}
\caption{Representative relative-gap trajectories for test seed $7000$
at $\kappa=10^4$, with $10\%$ and $100\%$ slow-mode gap shares.
The horizontal line indicates $10^{-4}$.}
\label{fig:ill-conditioned-traces}
\end{figure}

At $\kappa=10^4$, the median PG times remain between 204 and 230,
while RGF times increase from 1580 to 2770 as $\omega$ increases
(Table~\ref{tab:ill-conditioned-times}). NM and GAP also improve on
HB and NAG-ODE for all listed shares. GNP improves on the first-order
baselines but is slower than HB, showing that Hessian information alone
does not ensure a shorter transient. Figure~\ref{fig:ill-conditioned-accuracy} tests whether this advantage
persists as the tolerance decreases. At $\kappa=10^4$, PG has the
smallest median permanent-entry time for every slow-mode share at
all three tested levels. Figure~\ref{fig:ill-conditioned-traces} shows the representative relative-gap trajectories 
at $\kappa=10^4$ and also reveals oscillations in several inertial trajectories. These results support the use of appropriately damped
inertial dynamics for optimization problems dominated by low-curvature directions.

\subsection{Application problems}\label{sec:experiment-results}
\paragraph{Nonlinear sensor calibration}
We estimate a six-dimensional parameter from $N=24$ noiseless
measurements $b=h(Ax^\star)$, where $h(s)=s+0.3\sin s$ acts
componentwise. The loss is
\begin{equation}\label{eq:sim-calibration}
f_C(x)=\frac1{2N}\|h(Ax)-b\|^2,\qquad f_C^\star=0.
\end{equation}
With design seed 41, set
$A=\sqrt N\,U\operatorname{diag}(s_1,\ldots,s_6)V^\top$,
$s_j=3^{(j-1)/5}$, where $U\in\mathbb R^{24\times6}$ and
$V\in\mathbb R^{6\times6}$ have orthonormal columns obtained by QR
factorization of Gaussian matrices. Set $x^\star=0.25z$ with
$z\sim\mathcal N(0,I_6)$. Since $0.7\le h'\le1.3$ and $A$ has
full column rank, $x^\star$ is the unique minimizer, the gap has
global quadratic growth, and $H(x^\star)\succ0$. Hence, the local
nondegenerate convergence results apply. However, the global GNP theorem
requiring convexity does not apply to this possibly nonconvex loss.

\paragraph{Realizable soft-label logistic regression}
Using the same $A$ and $x^\star$, generate
$\pi_i=(1+\exp(-a_i^\top x^\star))^{-1}$ and minimize
\begin{equation}\label{eq:sim-logistic}
f_L(x)=\frac1N\sum_{i=1}^N
\left[\log(1+\exp(a_i^\top x))-\pi_i a_i^\top x\right].
\end{equation}
The optimal value is the mean binary entropy
$f_L^\star=-N^{-1}\sum_i[\pi_i\log\pi_i+(1-\pi_i)\log(1-\pi_i)]$.
This exact value is available because the soft labels are realizable;
the identity does not hold for general binary response data.
Full column rank and $0<\pi_i<1$ give strict convexity, properness,
and a positive-definite Hessian at the unique minimizer. Hence the
global GNP, NM, and GAP conclusions apply. For calibration and logistic
regression, each seed generates $d\sim\mathcal N(0,I_6)$ and the
paired initial state $x(0)=x^\star+d/\|d\|$.

\paragraph{Smooth image deconvolution}
Consider
\begin{equation}\label{eq:sim-deconvolution}
f_D(x)=\tfrac12\|Kx-y\|^2+\tfrac\lambda2\|x\|^2,
\qquad y=Kx_{\rm true}+\xi,\qquad\lambda=0.01.
\end{equation}
The reference image $x_{\rm true}$ is
\href{https://docs.scipy.org/doc/scipy/reference/generated/scipy.datasets.ascent.html}
{SciPy's ascent image}, normalized to $[0,1]$ and reduced from
$512\times512$ to $128\times128$ by block averaging. Pixel vectors
are scaled by $1/128$, so Euclidean error equals image RMSE.
The reflecting-boundary blur has orthonormal discrete cosine transform
multiplier $\widehat K_{ij}=\exp[-2\pi^2(i^2+j^2)/128^2]$.
Each seed generates Gaussian noise with pixel standard deviation $0.01$.
All methods start at $x(0)=y$. The offline reference
$\widehat x^\star=\widehat K\widehat y/(\widehat K^2+\lambda)$ defines
the optimization error and supplies $f_D^\star$ to GAP.
Since $H=K^\top K+\lambda I\succ0$, the global quadratic-objective
results apply. 

\paragraph{Settings and evaluation}
All three applications use $\sigma=0.8$ for GAP. With
$D_0=\|x(0)-x^\star\|$, we measure
\begin{equation}\label{eq:sim-event}
r(t)=\frac{\max\{\|x(t)-x^\star\|,\|\dot x(t)\|\}}{D_0},
\qquad \tau_\epsilon=\inf\{t:r(t)\le\epsilon\}.
\end{equation}
The velocity is the physical velocity of each flow. For each application
and each damped method, coefficients are tuned independently on
validation seeds $6000$--$6002$ over
$\{0.1,0.25,0.5,1,2,4\}$, with one endpoint extension by
$\{0.025,0.05\}$ or $\{8,16\}$ if needed, and then fixed for five
paired tests with seeds $8000$--$8004$. Unlike
\eqref{eq:ill-experiment-damping}, damping here has no spectral factor.
We report median $\tau_{10^{-3}}$ and terminate at $r\le10^{-4}$
or $t=1000$.

\begin{table}[tb]
\centering\small
\caption{Tuned damping coefficient $c$ for each application. Median first-entry times $\tau_{10^{-3}}$ among five paired tests.}
\label{tab:applications}
\begin{tabular}{@{}lrrrrrr@{}}\toprule
& \multicolumn{2}{c}{Calibration} & \multicolumn{2}{c}{Logistic}
& \multicolumn{2}{c}{Deconvolution}\\
Method & $c$ & $\tau_{10^{-3}}$ & $c$ & $\tau_{10^{-3}}$ & $c$ & $\tau_{10^{-3}}$\\\midrule
GF & --- & 4.222 & --- & 25.553 & --- & 540.518\\
RGF & --- & 1.603 & --- & 4.988 & --- & 7.741\\
HB & 2 & 7.632 & 1 & 21.941 & 0.25 & 113.545\\
NAG-ODE & 4 & 9.779 & 4 & 24.527 & 4 & 114.498\\
PG & 2 & 5.382 & 1 & 9.420 & 0.25 & 14.574\\
GNP & 2 & 5.178 & 0.5 & 14.708 & 0.05 & 71.044\\
NM & 2 & 3.866 & 1 & 6.018 & 0.25 & 6.665\\
GAP & 2 & 4.426 & 1 & 10.226 & 0.25 & 21.339\\\bottomrule
\end{tabular}
\end{table}
\begin{figure}[tb]
\centering\includegraphics[width=\textwidth]{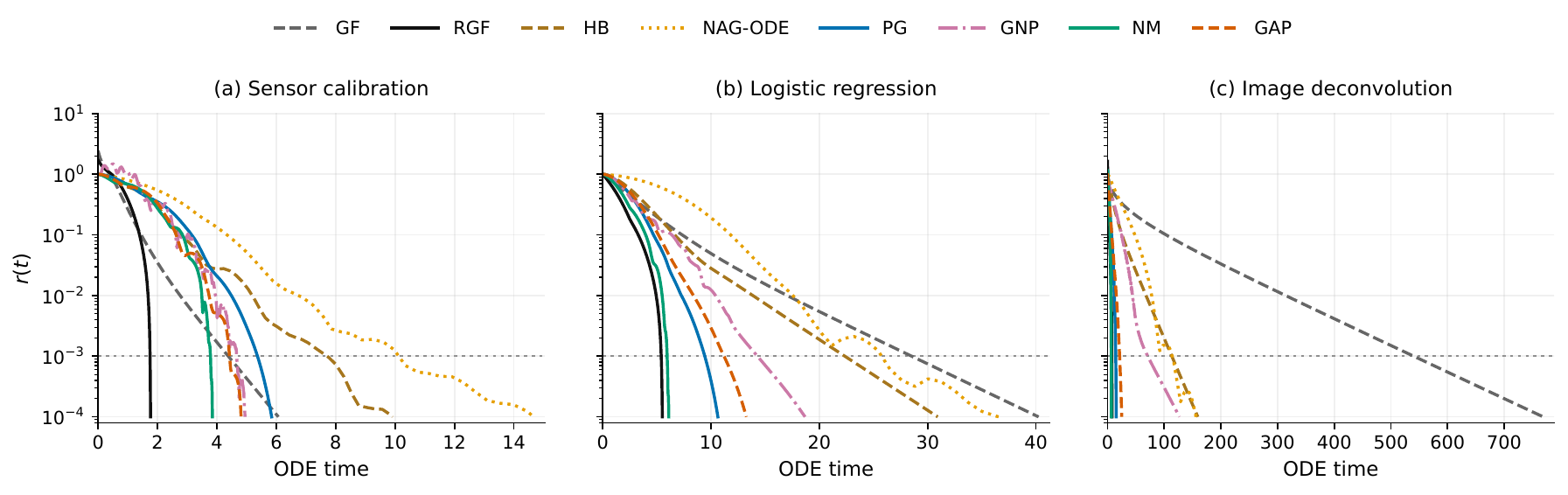}
\caption{Application trajectories for test seed $8000$: (a) sensor
calibration, (b) logistic regression, and (c) image deconvolution.
The horizontal dotted line marks $r=10^{-3}$; each trajectory ends
at its first entry into $r\le10^{-4}$.}
\label{fig:application-residuals-linear}
\end{figure}
\paragraph{Results and interpretation}
As shown in Table~\ref{tab:applications}, RGF has the shortest median time for calibration and logistic regression,
whereas NM is fastest for deconvolution.
The inertial methods need time to build velocity from rest; acceleration
does not imply an advantage over every transient interval.
Figure~\ref{fig:application-residuals-linear} also shows that the
initial diagnostic values need not coincide, because $r$ includes
the nonzero initial speed of first-order flows.
As observed, RGF is faster than PG in all three applications. This contrasts with the strongly
ill-conditioned, controlled-energy experiment: the initialization
$x(0)=y$, the modal error distribution, and the damping design differ. With unit restoring gains and independently tuned
damping, PG, GNP, NM, and GAP all improve on HB and NAG-ODE in these
comparisons, but do not uniformly outperform RGF. These observations
characterize finite-accuracy transients and do not establish a general
ranking of finite-time convergence rates. However, compared with first-order methods, canonical second-order flows
provide a natural formulation for mechanical systems and allow separate
tuning of restoring and damping terms. The previous ill-conditioned
experiment also show that the inertial design can accelerate convergence.



\section{Conclusion}\label{sec:conclusion}
This paper develops a constructive Lyapunov framework for finite-time
second-order optimization beyond homogeneity matching. It establishes
local finite-time stability for powered-gradient dynamics throughout
$0<\alpha<\beta<1$ under explicit gradient remainder conditions and
derives settling-time bounds under suitable geometric assumptions.
The GNP, nonlinear-momentum, and objective-gap designs provide
alternative energy constructions with distinct information requirements.
The slow-mode analysis and experiments show that appropriately damped
inertia can improve convergence on ill-conditioned problems, while
confirming that second-order methods are not uniformly faster then the first-order ones. Future work will address weaker global
conditions, robustness to gradient or optimal-value errors, and fixed-time convergence without depending the initial states.

\section*{Statement on the use of AI}
The authors used AI models, specifically GPT Sol 5.6 and GPT Astra,
to assist in developing this work through an iterative process.
Starting from a research plan formulated by the authors, these tools
supported the formalization and generalization of the results.
The authors independently re-derived all mathematical arguments
and revised their presentation for clarity and conciseness.
They take full responsibility for the correctness and presentation in this manuscript.

\end{document}